\documentclass[11pt,reqno]{amsart}
\usepackage[T1]{fontenc}
\usepackage{lmodern}
\usepackage[a4paper,margin=26mm,headheight=14pt]{geometry}
\usepackage{amsmath,amssymb,mathtools,xcolor,tikz}
\usepackage[expansion=false]{microtype}
\definecolor{sea}{HTML}{006862}
\definecolor{rust}{HTML}{AD4225}
\usepackage[colorlinks,linkcolor=sea,citecolor=sea,urlcolor=sea,
 pdfauthor={Per Alexandersson},
 pdftitle={Nonreal zeros for two-row skew shapes, nonnesting rooks and flow polytopes}]{hyperref}
\newtheorem{thm}{Theorem}[section]
\newtheorem{prop}[thm]{Proposition}
\theoremstyle{definition}
\newtheorem{ex}[thm]{Example}
\DeclareRobustCommand{\defin}[1]{\ifmmode\textcolor{blue}{#1}\else
  \textcolor{blue}{\emph{#1}}\fi}

\newcommand{\doilink}[1]{\href{https://doi.org/#1}{doi:\nolinkurl{#1}}}
\newcommand{\ii}{\mathrm i}
\newcommand{\ZZ}{\mathbb Z}
\newcommand{\ord}{\mathcal O}
\newcommand{\FF}{\mathcal F}
\DeclareMathOperator{\SYT}{SYT}
\DeclareMathOperator{\ndes}{ndes}
\DeclareMathOperator{\des}{des}
\newcommand{\valley}{\mathtt{EN}}
\newcommand{\peak}{\mathtt{NE}}
\newcommand{\north}{\mathtt{N}}
\newcommand{\east}{\mathtt{E}}
\date{}
\title[Nonreal zeros for two-row skew shapes]{Nonreal zeros for two-row skew shapes,\\
 nonnesting rooks and flow polytopes}
\author{Per Alexandersson}
\address{Department of Mathematics, Stockholm University, SE-106 91 Stockholm, Sweden}
\email{per.w.alexandersson@gmail.com}
\keywords{Standard Young tableau, natural descent, order polytope,
nonnesting rook placement, flow polytope, real-rootedness}
\subjclass[2020]{Primary 05A15, 05E14. Secondary 06A07, 52B20, 26C10}
\begin{document}
\begin{abstract}
Ferroni, Morales and Panova asked whether the $h^*$-polynomial of
the order polytope of a skew shape is always real-rooted.
We give a counterexample of shape $(51,44)/(6)$. Using a bijection from
joint work with A.~Jal, we obtain a straight Ferrers board whose
nonnesting rook polynomial has nonreal zeros.
We also realize the order polytope as the unit-flow polytope of a
simple planar acyclic directed graph.
\end{abstract}
\maketitle

\section{Introduction}

\begin{figure}[!ht]
\centering
\begin{tikzpicture}[x=2.65mm,y=2.65mm,font=\small,>=stealth]
 \draw[step=1,black!55,thin] (6,0) grid (51,1);
 \draw[step=1,black!55,thin] (0,-1) grid (44,0);
 \draw[thick] (0,-1)--(0,0)--(6,0)--(6,1)--(51,1)--(51,0)
   --(44,0)--(44,-1)--cycle;
 \draw[sea,thick] (6,1)--(6,-1) (44,1)--(44,-1);
 \foreach \l/\r/\n in {0/6/6,6/44/38,44/51/7}{
   \draw[<->,black!80] (\l+.1,2.25)--node[fill=white,inner sep=1pt] {$\n$}
      (\r-.1,2.25);
 }
\end{tikzpicture}
\caption{The skew shape $(51,44)/(6)$ has $38$ columns of height two
and overhangs of lengths $6$ and $7$.}
\label{shape}
\end{figure}
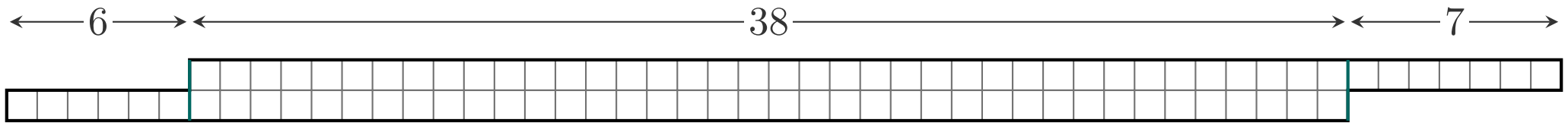

L.~Ferroni, A.~H.~Morales and G.~Panova
\cite[Question~8.1]{FerroniMoralesPanova2026} asked whether the
$h^*$-polynomial of the order polytope of a skew shape $\lambda/\mu$
is always real-rooted.\footnote{We refer to the numbering in the
arXiv versions whenever available.}
The two-row shape in Figure~\ref{shape} gives a counterexample.

Let $\defin{P_{\lambda/\mu}}$ be the poset of cells of $\lambda/\mu$
ordered coordinatewise, with rows numbered from the top.
We write $\defin{\SYT(\lambda/\mu)}$ for the set of \defin{standard Young tableaux}
of shape $\lambda/\mu$. An entry $i$ of $T\in\SYT(\lambda/\mu)$ is a
\defin{natural descent} if $i+1$ is in a higher row, and an
\defin{ordinary descent} if $i+1$ is in a lower row. We denote the respective
numbers by $\defin{\ndes(T)}$ and $\defin{\des(T)}$, and set
\[
 \defin{N_{\lambda/\mu}(t)}\coloneqq
 \sum_{T\in\SYT(\lambda/\mu)}t^{\ndes(T)},\qquad
 \defin{W_{\lambda/\mu}(t)}\coloneqq
 \sum_{T\in\SYT(\lambda/\mu)}t^{\des(T)}.
\]
Labeling the cells row by row from the top, we see that the natural
descents of $T$ are the descents of the corresponding linear extension.
Thus $N_{\lambda/\mu}(t)$ is the $h^*$-polynomial in question,
see~\eqref{ehr}.

In joint work with A.~Jal~\cite[Corollaries~5.8--5.10]{AlexanderssonJal2024x},
we associated a rook board to each poset of width two.
For a two-row skew shape, we obtain a straight board. Its $j$th row
records the top-row cells incomparable with the $j$th bottom-row cell
of the skew shape. In Figure~\ref{shape} the first six bottom-row
cells are each incomparable with all $45$ top-row cells. The next is incomparable
with $44$, and so on. In Section~\ref{paths} we describe the bijection
taking a tableau with $k$ natural descents to a nonnesting placement
of $k$ rooks on this board.

\begin{thm}\label{main}
For $\lambda/\mu=(51,44)/(6)$ both descent polynomials have degree
$44$ and exactly one nonreal conjugate pair. The polynomial
$N_{\lambda/\mu}(t)$ has $42$ distinct negative zeros and
$W_{\lambda/\mu}(t)$ has $41$ distinct negative zeros and a simple
zero at the origin.

The nonnesting rook polynomial of the straight board
$\theta=(45^6,44,43,\dotsc,7)$ is $N_{\lambda/\mu}(t)$.
This is also the $h^*$-polynomial of the unit-flow polytope of a
simple planar acyclic directed graph.
\end{thm}

\subsection*{Consequences of Theorem~\ref{main}}
The polynomial $N_{(51,44)/(6)}(t)$ answers the question of Ferroni,
Morales and Panova in the negative, although its coefficients are
ultra-log-concave. For straight shapes we still conjecture that
$N_\lambda(t)$ is real-rooted~\cite{AlexanderssonOpen}.

For ordinary descents, the two-row ribbon $(21,11)/(10)$ gives
P.~Br\"and\'en's counterexample to the Neggers--Stanley conjecture
\cite{Branden2004Neggers}. In Section~\ref{exact} we give the $17$-cell
counterexample $(15,8)/(6)$. A.~Lavault~\cite[Theorem~1]{Lavault2026Skew}
independently found the same example up to rotation.

J.~R.~Stembridge's naturally labeled poset on $17$ elements
\cite{Stembridge2007NeggersStanleyCounter} gives a skew board whose
nonnesting rook polynomial has nonreal zeros~\cite{AlexanderssonJal2024x}.
Our straight board $\theta$ disproves the real-rootedness assertion
and both interlacings in our earlier conjecture with Jal
\cite[Conjecture~6.1]{AlexanderssonJalDiVA}. It also answers
Jal's Question~3.1.2~\cite{Jal2025Thesis} in the negative, since
deleting rows and columns from $\theta$ cannot produce $(3,3,2)/(1)$.

The unit-flow polytope in Theorem~\ref{main} answers the general
real-rootedness question of B.~Braun and Jal~\cite[Introduction]{BraunJal2026x}
in the negative. In Section~\ref{geometry} we also realize
$N_{(51,44)/(6)}(t)$ as a $\nu$-Narayana polynomial,
the Hilbert numerator of a Richardson variety and the $h^*$-polynomial
of a Gelfand--Tsetlin face. The tableau description uses both lower
and upper flags. The conjectures for key polynomials and stretched
skew Schur polynomials~\cite{AlexanderssonOpen} remain open.

\section{Two-row tableaux, lattice paths and rooks}\label{paths}

Recall that the \defin{order polytope} $\defin{\ord(P)}$ of a finite poset $P$
consists of the order-preserving maps $P\to[0,1]$. For the cell poset
$P=P_{\lambda/\mu}$, where $|\lambda/\mu|=n$, we have
\begin{equation}\label{ehr}
 \sum_{m\ge0}|m\ord(P)\cap\ZZ^n|\,t^m
 =\frac{N_{\lambda/\mu}(t)}{(1-t)^{n+1}}.
\end{equation}
Indeed, sorting the cells by their values, breaking ties in row order,
gives a linear extension of $P$. Along the extension the values increase
weakly, with a strict increase required at each natural descent.
Thus a tableau with $k$ natural descents contributes $\binom{m+n-k}{n}$
lattice points, giving~\eqref{ehr}. See also R.~Stanley~\cite{Stanley86TwoPosetPolytopes}.

From now on let $\lambda/\mu=(a+d,b)/(d)$, where $1\le d<b\le a+d$.
The rows have lengths $a,b$ and overlap in $b-d$ columns.
Read the entries $1,2,\dotsc,a+b$ in order, taking a north step $\north$
for an entry in the first row and an east step $\east$ for one in the second.
The column inequalities say precisely that the path from $(0,0)$ to
$(b,a)$ stays in the region
\begin{equation}\label{prefix}
 x\le y+d.
\end{equation}
Natural descents are valleys $\valley$ and ordinary descents are peaks $\peak$.

Following~\cite{AlexanderssonJal2024x}, let $\defin{M_\theta(t)}$ enumerate
\defin{nonnesting rook placements} on the Ferrers board $\theta$ by number
of rooks. That is, the rooks lie in distinct rows and their column indices
decrease strictly from top to bottom.

\begin{prop}\label{count}
Let $\lambda/\mu=(a+d,b)/(d)$, where $1\le d<b\le a+d$. Then
\begin{align}
 [t^k]N_{\lambda/\mu}(t)&=\binom ak\binom bk-
              \binom{a+d-1}{k-1}\binom{b-d+1}{k+1}, \label{hk}\\
 [t^k]W_{\lambda/\mu}(t)&=\binom ak\binom bk-
              \binom{a+d+1}{k}\binom{b-d-1}{k}. \label{wk}
\end{align}
Moreover, $N_{\lambda/\mu}(t)=M_\theta(t)$, where
$\theta_j=\min\{a,a+d-j\}$ for $1\le j\le b$, omitting a final zero.
\end{prop}

Here and below $\binom nk=0$ unless $0\le k\le n$.
The formulas are classical, see C.~Krattenthaler
\cite[Theorem~10.14.1, (10.123)--(10.124)]{Krattenthaler2015}
and Krattenthaler and S.~G.~Mohanty~\cite{KrattenthalerMohanty1993}.
We give the reflection argument, as it also gives the rook placement.

\begin{figure}[!ht]
\centering
\begin{tikzpicture}[x=.575cm,y=.575cm,font=\small]
\foreach \x/\v in {2/1,3/3,4/4,5/7,6/9}
 {\draw[gray] (\x,0) rectangle ++(1,1);
 \node at (\x+.5,.5) {\v};}
\foreach \x in {0,...,3} \draw[gray] (\x,-1) rectangle ++(1,1);
\node at (1.5,-.5) {5};
\foreach \x/\v in {0/2,2/6,3/8}
 \node[text=rust] at (\x+.5,-.5) {\bfseries \v};
\node at (3.5,-1.85) {$\mathtt{N\textcolor{rust}{E}\mid
 NNE\textcolor{rust}{E}\mid N\textcolor{rust}{E}\mid N}$};
\draw[->,thick,sea] (7.7,0)--(9.2,0);
\begin{scope}[shift={(10,-2.5)}]
\draw[step=1,black!16] (0,0) grid (4,5);
\draw[thick,dashed,black!65] (0,0)--(2,0)--(2,1)--(3,1)--(3,2)--(4,2)--(4,5);
\draw[very thick,sea] (0,0)--(0,1)--(1,1)--(1,3)--(3,3)--(3,4)--(4,4)--(4,5);
\foreach \x/\y in {1/1,3/3,4/4} \fill[rust] (\x,\y) circle(.145);
\end{scope}
\draw[->,thick,sea] (14.8,0)--(16.3,0);
\begin{scope}[shift={(17,2)}]
\foreach \r/\last in {1/5,2/5,3/4,4/3}{
 \foreach \c in {1,...,\last} \draw[gray] (\c-1,-\r) rectangle ++(1,1);}
\foreach \r/\c in {1/4,3/2,4/1} \fill[rust] (\c-.5,.5-\r) circle(.21);
\end{scope}
\end{tikzpicture}
\caption{From a tableau of skew shape $(7,4)/(2)$ to a nonnesting
rook placement on the straight board $(5,5,4,3)$. Each valley gives
one rook. The dashed path is the lowest path satisfying~\eqref{prefix}.}
\label{wordfig}
\end{figure}
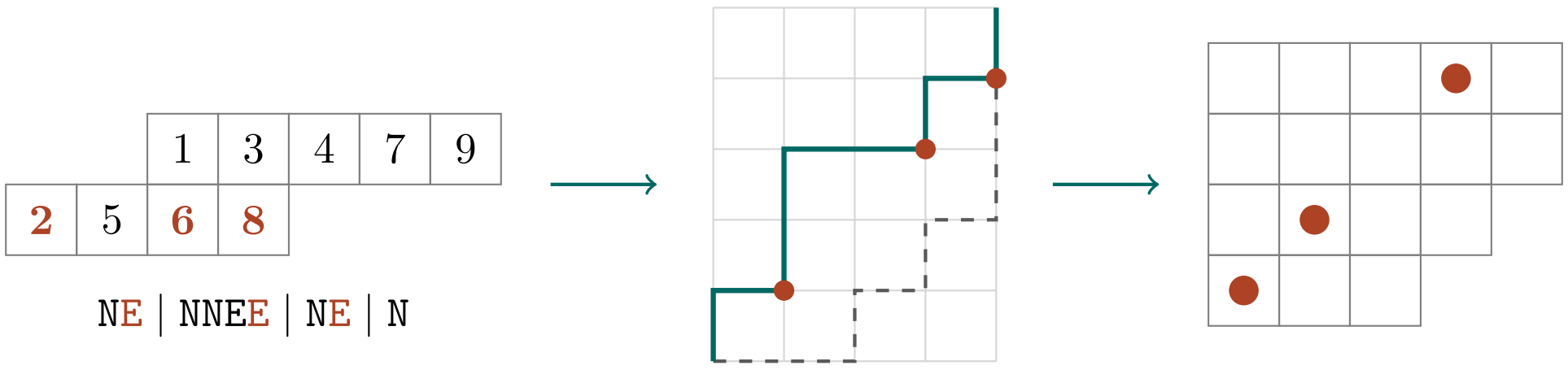

\begin{proof}
A path with $k$ valleys $(x_i,y_i)$ is determined by the two increasing lists
\[
  1\le x_1<\dotsb<x_k\le b,\qquad 0\le y_1<\dotsb<y_k<a.
\]
Indeed, cutting at the valleys gives $k+1$ paths, each consisting
of north steps followed by east steps. This gives
$\binom bk\binom ak$ paths before imposing~\eqref{prefix}.
It suffices to check $x_i\le y_i+d$ at the valleys, since $b\le a+d$.
Number the bottom-row cells from left to right and the top-row cells
from right to left. The $j$th bottom cell and the $r$th top cell are
incomparable precisely when $r\le a+d-j$. Thus their incomparable
pairs form the straight board $\theta$. The valley condition puts
a rook at $(x_i,a-y_i)$ on this board for each $i$. This gives the
desired bijection, see Figure~\ref{wordfig} and~\cite{AlexanderssonDyckPaths}.

To count the excluded paths, compare the lists $(x_i)$ and $(y_i+d)$.
Let $s$ be the first integer for which the second list has more entries
at most $s$ than the first. Such an $s$ exists precisely when some
$x_i>y_i+d$. The excess is one and $d\le s<b$.
Interchange the entries greater than $s$ in the two lists. We obtain
a $(k-1)$-subset of $[1,a+d-1]$ and a $(k+1)$-subset of $[d,b]$.
Conversely, for any such pair the excess is positive by $b-1$,
so we recover $s$ and undo the interchange. This proves~\eqref{hk}.

For $k$ peaks $(x_i,y_i)$ we have $0\le x_1<\dotsb<x_k<b$ and
$1\le y_1<\dotsb<y_k\le a$. To check~\eqref{prefix} at the ends
of the east runs, compare
\[
 (x_1,\dotsc,x_k,b)\qquad\text{and}\qquad(d,y_1+d,\dotsc,y_k+d).
\]
The same interchange gives a $k$-subset of $[0,a+d]$ and a
$(k+2)$-subset of $[d,b]$ containing $d$ and $b$. The excess
is already positive at $b-1$, so the inverse interchange restores
both prescribed endpoints. This gives~\eqref{wk}.
\end{proof}

\begin{ex}\label{running}
The tableau of shape $(7,4)/(2)$ in Figure~\ref{wordfig} has natural
descents $2,6,8$ and ordinary descents $1,4,7$. For instance, the
valley after step $6$ is at $(3,3)$, giving a rook in row $3$ and
column $5-3=2$. By Proposition~\ref{count},
\begin{align*}
 N_{(7,4)/(2)}(t)&=1+17t+54t^2+40t^3+5t^4,\\
 W_{(7,4)/(2)}(t)&=\phantom{1+{}}12t+60t^2+40t^3+5t^4.
\end{align*}
Note that $17=5+5+4+3$ counts the possible positions of a single rook,
and all $\binom53\binom43=40$ paths with three valleys satisfy~\eqref{prefix}.
\end{ex}

\section{The shape \texorpdfstring{$(51,44)/(6)$}{(51,44)/(6)}}\label{exact}

\begin{proof}[Proof of Theorem~\ref{main}]
Let $\lambda/\mu=(51,44)/(6)$. By Proposition~\ref{count},
\begin{align*}
 [t^k]N_{\lambda/\mu}(t)&=\binom{45}k\binom{44}k-\binom{50}{k-1}\binom{39}{k+1},\\
 [t^k]W_{\lambda/\mu}(t)&=\binom{45}k\binom{44}k-\binom{52}k\binom{37}k .
\end{align*}
Both polynomials have degree $44$ and are squarefree. A direct
computation gives $42$ and $41$ negative zeros, respectively.
The only other real zero is $0$ for $W_{\lambda/\mu}(t)$.
The board follows from Proposition~\ref{count} and the flow polytope
from Proposition~\ref{flow} below.
\end{proof}

The nonreal zeros of $N_{(51,44)/(6)}$ are approximately
$-36.178360\pm0.557036\,\ii$. Transposing the board gives
\[
 N_{(51,44)/(6)}(t)=M_{(45^6,44,43,\dotsc,7)}(t)
                  =M_{(44^7,43,42,\dotsc,6)}(t).
\]
Both boards have $45\cdot44-\binom{39}{2}=1239$ cells.
Applying~\cite[Corollary~4.1]{AlexanderssonJal2024x} to the board
with $44$ rows gives ultra-log-concavity, i.e.,
$[t^k]N_{(51,44)/(6)}(t)/\binom{44}{k}$ is log-concave in $k$.

\subsection*{Ordinary descents}
For straight shapes, real-rootedness of $W_\lambda$ follows from
F.~Brenti's theorem on column-strict labelings~\cite{Brenti1989},
see also~\cite[Theorem~3.3]{ChenYangZhang2018Rectangular}.
Br\"and\'en's poset $P_{11,11}$~\cite{Branden2004Neggers} consists of two
$11$-element chains with the minimum of one below the maximum of the other.
This is the cell poset of $(21,11)/(10)$. Giving the bottom row the smaller labels,
we obtain $W_{(21,11)/(10)}(t)=\sum_{k=1}^{11}\binom{11}k^2t^k$
by~\eqref{wk}.

Lavault~\cite[Theorem~5]{Lavault2026Skew} classifies the two-row
ribbons for which the ordinary descent polynomial is real-rooted.
Rotating his example $(15,9)/(7)$ by $180^\circ$ gives $(15,8)/(6)$.
By~\eqref{wk},
\[
 W_{(15,8)/(6)}(t)=56t+1008t^2+4704t^3+8820t^4+
        7056t^5+2352t^6+288t^7+9t^8,
\]
which has one nonreal conjugate pair.

\section{Flow polytopes and Richardson varieties}\label{geometry}

\subsection*{A planar graph}
K.~M\'esz\'aros, A.~H.~Morales and J.~Striker
\cite[Theorems~3.11 and~3.14]{MeszarosMoralesStriker2019} relate order
polytopes and flow polytopes via planar duality. For two rows we need
only take successive differences.

Write $h=b-d$ for the overlap. To the path
$v_1\to\dotsb\to v_{h+1}$ add a source $s$, a sink $t$ and the arcs
$s\to v_i$ and $v_i\to t$ for all $i$. Give $s\to v_1$ multiplicity
$d+1$ and $v_{h+1}\to t$ multiplicity $a-h+1$.
Denote this graph by $G$. Its \defin{unit-flow polytope} $\defin{\FF(G)}$
consists of the nonnegative flows of strength one from $s$ to $t$,
with flow conserved at each $v_i$. We use the integer flow lattice.

\begin{prop}\label{flow}
The polytopes $\ord(P_{\lambda/\mu})$ and $\FF(G)$ are integrally
equivalent. We may take the graph to be simple, planar and acyclic.
\end{prop}

\begin{proof}
A point in $m\ord(P_{\lambda/\mu})$ consists of two rows
\[
  0=x_0\le x_1\le\dotsb\le x_a\le x_{a+1}=m,\qquad
  0=y_0\le y_1\le\dotsb\le y_b\le y_{b+1}=m,
\]
with $x_i\le y_{d+i}$ for $1\le i\le h$.
Assign the successive differences of the $y_i$ to the arcs out of $s$
and those of the $x_i$ to the arcs into $t$, in order of increasing
vertex index. Fix any order on parallel arcs.
The first $i$ vertices receive $y_{d+i}$ from $s$ and send $x_i$ to $t$.
Thus the flow on $v_i\to v_{i+1}$ is
\begin{equation}\label{gaps}
 y_{d+i}-x_i,
\end{equation}
which is nonnegative precisely by the $i$th column inequality.
Partial sums recover both rows, and both maps preserve integrality.

Draw the path horizontally with $s$ above and $t$ below.
Subdivide all but one arc in each parallel class once. At each new vertex the two
arcs carry the same flow, so this preserves integral equivalence.
\end{proof}

\begin{figure}[!ht]
\centering
\begin{tikzpicture}[x=1cm,y=1cm,>=stealth,font=\small,
 vertex/.style={draw=sea,fill=sea!5,thick,circle,minimum size=7.5mm,inner sep=1pt},
 edge/.style={->,thick,draw=sea}, value/.style={fill=white,inner sep=2pt}]
\node[vertex] (s) at (0,1.52) {$s$};
\node[vertex] (t) at (0,-1.52) {$t$};
\foreach \i/\x in {1/-3.45,2/0,3/3.45}
 \node[vertex] (v\i) at (\x,0) {$v_{\i}$};
\draw[edge] (s)--node[value] {$(2,3,1)$} (v1);
\draw[edge] (s)--node[value] {$2$} (v2);
\draw[edge] (s)--node[value] {$2$} (v3);
\draw[edge] (v1)--node[value] {$1$} (t);
\draw[edge] (v2)--node[value] {$2$} (t);
\draw[edge] (v3)--node[value] {$(1,3,2,1)$} (t);
\draw[edge,rust] (v1)--node[value,text=rust] {$5$} (v2);
\draw[edge,rust] (v2)--node[value,text=rust] {$5$} (v3);
\end{tikzpicture}
\caption{The flow corresponding to $x=(1,3,4,7,9)$ and $y=(2,5,6,8)$.
Tuples indicate parallel arcs. The two differences in~\eqref{gaps}
are $6-1=8-3=5$.}
\label{flowfig}
\end{figure}
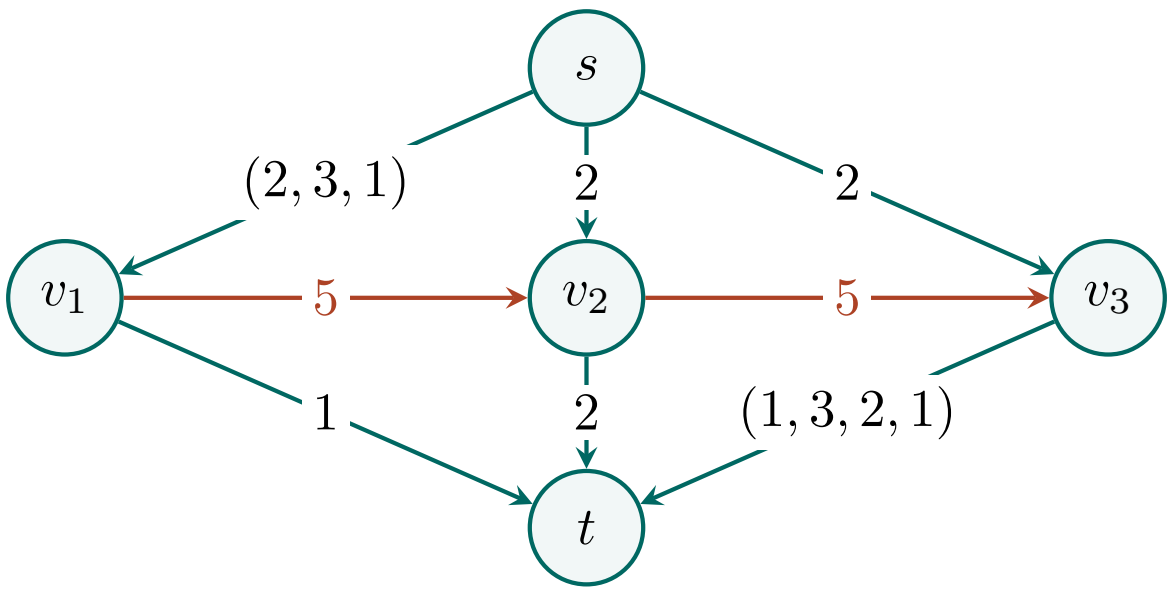

\begin{ex}\label{flowex}
For $m=10$ the tableau in Figure~\ref{wordfig} gives the flow in
Figure~\ref{flowfig}. For instance, $v_1$ receives $2+3+1=6$ units
and sends one to $t$ and five to $v_2$.
\end{ex}

For $(51,44)/(6)$ the graph has $41$ vertices and $129$ arcs.
The $6+7$ subdivisions give $54$ vertices and $142$ arcs, so that
$\dim\FF(G)=142-54+1=89$.

\subsection*{The \texorpdfstring{$\nu$}{nu}-Tamari complex}
Prepending a north step to each path in Section~\ref{paths} gives
precisely the paths weakly above
\[
 \defin{\nu}\coloneqq\north\east^d(\north\east)^h\north^{a-h}.
\]
This preserves valleys, so $N_{\lambda/\mu}(t)$ is the $\nu$-Narayana
polynomial. By M.~von Bell, R.~S.~Gonz\'alez D'Le\'on,
F.~A.~Mayorga Cetina and M.~Yip
\cite[Theorem~1.4 and Corollary~4.11]{BellDLeonCetinaYip2023}, it is
also the $h^*$-polynomial of the $\nu$-caracol flow polytope and the
$h$-polynomial of the associated $(I,J)$-Tamari complex.

\begin{prop}\label{caracol}
For $\nu$ as above, the $\nu$-caracol flow polytope is integrally
equivalent to a lattice pyramid over $\ord(P_{\lambda/\mu})$.
\end{prop}

\begin{figure}[!ht]
\centering
\begin{tikzpicture}[x=1cm,y=1cm,>=stealth,font=\small,
 dot/.style={draw,circle,minimum size=6.5mm,inner sep=1pt},
 arcflow/.style={->,thick,draw=sea}]
\foreach \x/\idx in {0/0,6.6/1}{
 \node[dot] (s\idx) at (\x,0) {$s$};
 \node[dot] (v\idx) at (\x+4,.82) {$v_1$};
 \node[dot] (t\idx) at (\x+4,-.82) {$t$};
}
\node[dot] (u) at (2,0) {$u$};
\draw[arcflow] (s0)--node[above] {$x+y$} (u);
\draw[arcflow] (u)--node[above] {$x$} (v0);
\draw[arcflow,rust] (u)--node[below] {$y$} (t0);
\draw[<->,thick] (4.75,0)--(5.85,0);
\draw[arcflow] (s1)--node[above] {$x$} (v1);
\draw[arcflow,rust] (s1)--node[below] {$y$} (t1);
\end{tikzpicture}
\caption{Contracting $s\to u$. The flow on $s\to t$ gives the
height in the pyramid. Only the affected arcs are shown.}
\label{split}
\end{figure}
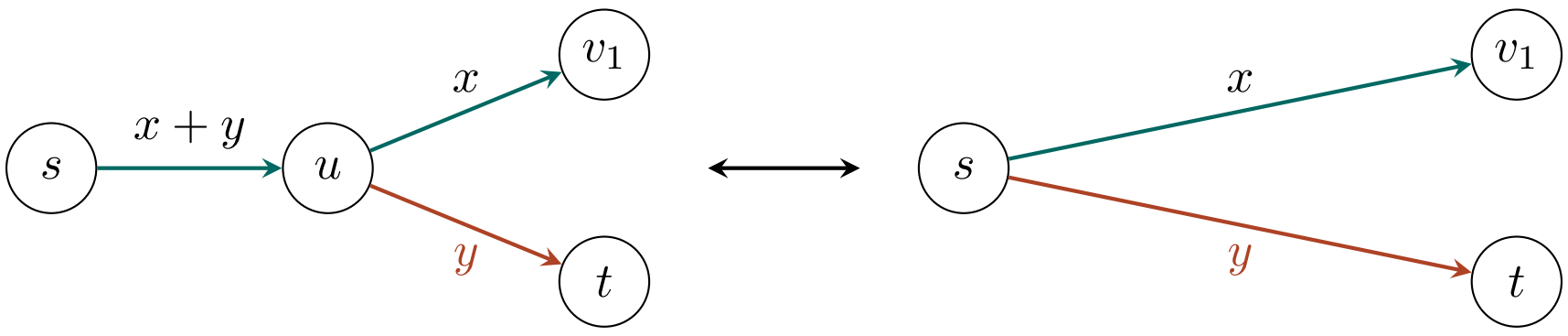

\begin{proof}
By~\cite[Definition~2.1]{BellDLeonCetinaYip2023}, the caracol graph
consists of the path $s\to u\to v_1\to\dotsb\to v_{a+1}\to t$,
$d$ arcs from $s$ to $v_1$, one from $s$ to each of $v_2,\dotsc,v_{h+1}$
and one to $t$ from each of $u,v_1,\dotsc,v_a$.

We may contract the unique incoming arc of an internal vertex, since
its flow is the sum of the outgoing flows. Contracting at $u$ gives
one more arc $s\to v_1$ and an arc $s\to t$, see Figure~\ref{split}.
Contracting at $v_{a+1},\dotsc,v_{h+2}$ in this order leaves
$a-h+1$ arcs from $v_{h+1}$ to $t$. We obtain $G$ with the extra
arc $s\to t$. Fixing the flow on this arc at $z$ leaves $(1-z)\FF(G)$
on $G$, giving a lattice pyramid over $\FF(G)$ and hence over
$\ord(P_{\lambda/\mu})$ by Proposition~\ref{flow}.
\end{proof}

For $(51,44)/(6)$ we have $\nu=\north\east^6(\north\east)^{38}\north^7$.
The caracol polytope thus has dimension $90$.

\subsection*{Richardson and positroid varieties}
An order ideal of $P_{\lambda/\mu}$ consists of two row prefixes of
lengths $u,v$ with $v\le u+d$. Hence
\[
 (u,v)\longmapsto(v+1,u+d+2)
\]
identifies the lattice of ideals with the interval
$[(1,d+2),(b+1,a+d+2)]$ in the componentwise order on pairs $i<j$.
The sublevel sets at $0,\dotsc,m-1$ identify lattice points of
$m\ord(P_{\lambda/\mu})$ with multichains of $m$ such pairs.

\begin{ex}\label{ideals}
Writing the pairs for Example~\ref{flowex} as columns gives
\[
 \begin{array}{|*{10}{c|}}\hline
 1&1&2&2&2&3&4&4&5&5\\ \hline
 4&5&5&6&7&7&7&8&8&9\\ \hline
 \end{array}
\]
For instance, the entries at most $6$ give $(u,v)=(3,3)$, so the
seventh column is $(4,7)$.
\end{ex}

By the standard monomial theorem of V.~Kreiman and V.~Lakshmibai
\cite[Theorem~3.3.2]{KreimanLakshmibai2004}, the corresponding products
of Pl\"ucker coordinates form a basis in degree $m$ for the homogeneous
coordinate ring of the Richardson variety indexed by this interval
in $\mathrm{Gr}(2,a+d+2)$. By~\eqref{ehr} its Hilbert series is
$N_{\lambda/\mu}(t)/(1-t)^{a+b+1}$.

For $(51,44)/(6)$ we obtain the interval $[(1,8),(45,53)]$ in
$\mathrm{Gr}(2,53)$. To see that this is a positroid variety, take
the matrix with columns $(1,u_i)^{\mathsf T}$, where
\[
 u_1=\dotsb=u_7=0<u_8<\dotsb<u_{45}<u_{46}=\dotsb=u_{53}=1.
\]
The ordered minors $u_j-u_i$ are nonnegative and vanish precisely
on pairs in $[1,7]$ or in $[46,53]$, i.e., outside the interval.
The corresponding Pl\"ucker coordinates generate both defining ideals
by~\cite[Theorem~5.15]{KnutsonLamSpeyer2013}
and~\cite[Proposition~3.4.2]{KreimanLakshmibai2004}.

\subsection*{Flagged tableaux and Gelfand--Tsetlin polytopes}
\begin{prop}\label{flags}
For $\lambda/\mu=(51,44)/(6)$, the lattice points of $m\ord(P_{\lambda/\mu})$
are in bijection with semistandard tableaux of shape $(m,m)$ with
row bounds $[1,45]$ and $[8,53]$, respectively. Their number is
\begin{equation}\label{flagcount}
 \binom{m+44}{44}\binom{m+45}{45}
 -\binom{m+38}{37}\binom{m+51}{52}.
\end{equation}
\end{prop}

\begin{proof}
The columns form precisely a multichain in $[(1,8),(45,53)]$.
With lower flags $\ell=(1,8)$ and upper flags $u=(45,53)$,
the flagged Jacobi--Trudi formula of M.~L.~Wachs~\cite{Wachs1985},
see~\cite[Eq.~(13.1)]{PostnikovStanley2008}, gives
\[
 \det\left(\binom{m-i+j+u_i-\ell_j}{u_i-\ell_j}\right)_{1\le i,j\le2}.
\]
Expanding gives~\eqref{flagcount}.
\end{proof}

\begin{prop}\label{gtface}
For $\lambda/\mu=(51,44)/(6)$, the order polytope $\ord(P_{\lambda/\mu})$
is integrally equivalent to the face of $\mathrm{GT}(1,1,0^{51})$ given
by $z_{7,2}=0$ and $z_{45,1}=1$.
\end{prop}

\begin{proof}
With top row $(1,1,0^{51})$, the interlacing inequalities
$z_{r+1,j}\ge z_{r,j}\ge z_{r+1,j+1}$ force all entries except
\[
 y_{1,c}=z_{c+1,2},\qquad y_{2,c}=z_{c,1}\qquad(1\le c\le51)
\]
to be zero or one. The $y_{i,c}$ increase weakly along rows and
down columns in $[0,1]$, giving the order polytope of a $2\times51$
rectangle. The two supporting equations fix the first six entries
of the top row at zero and the last seven of the bottom row at one.
Deleting these entries gives the desired integral equivalence.
\end{proof}

\begin{ex}
For $m=1$ the flags in Proposition~\ref{flags} leave
$\binom{53}{2}-\binom72-\binom82=1329$ columns, in agreement with
$90+[t]N_{(51,44)/(6)}(t)$ in~\eqref{ehr}. Omitting the lower bound
on the second row adds $21$ tableaux, and omitting the upper bound
on the first row instead adds $28$.
\end{ex}

The face in Proposition~\ref{gtface} has $h^*$-polynomial
$N_{(51,44)/(6)}(t)$. No restriction on the weight is needed.
The key polynomial conjecture~\cite{AlexanderssonOpen}, also stated
in~\cite[Conjecture~6.3]{GaoLiuYangZhao2026x},
concerns specific unions of reduced Kogan faces
\cite{KiritchenkoSmirnovTimorin2010,AlexanderssonAlhajjar2018}.
The conjecture for stretched skew Schur polynomials~\cite{AlexanderssonOpen}
requires the same alphabet in both rows.

\subsection*{Supplementary material}
The accompanying code verifies the root counts in Section~\ref{exact}.

\subsection*{Use of AI}
We used OpenAI's ChatGPT to develop the examples and proofs, check
the computations and draft this manuscript.

\begingroup
\raggedright
\bibliographystyle{amsalpha}
\bibliography{SkewZeros}
\endgroup
\end{document}